\documentclass[11pt]{amsart}
\usepackage[margin=1.15in]{geometry}
\usepackage{amsmath,amssymb,amsthm,mathtools,enumitem,xcolor,tcolorbox,booktabs,tabularx,array,longtable,soul}
\usepackage[colorlinks=true,linkcolor=blue,citecolor=blue,urlcolor=blue]{hyperref}
\newtheorem{theorem}{Theorem}[section]
\newtheorem{lemma}[theorem]{Lemma}
\newtheorem{proposition}[theorem]{Proposition}
\newtheorem{corollary}[theorem]{Corollary}
\theoremstyle{definition}

\theoremstyle{remark}
\newtheorem{remark}[theorem]{Remark}

\newcommand{\R}{\mathbb{R}}
\newcommand{\Sn}{\mathbb{S}^n}
\newcommand{\la}{\lambda}
\newcommand{\Om}{\Omega}

\DeclareMathOperator{\diam}{diam}
\DeclareMathOperator{\Hess}{Hess}

\DeclareMathOperator{\diver}{div}

\DeclareMathOperator{\Ric}{Ric}

\newtcolorbox{redbox}{
  coltext=red,          % Makes the font red
  colback=white,        % White background inside the box
  colframe=red,         % Red border color (change to black if preferred)
  boxrule=1pt,          % Border thickness
  arc=3pt               % Slightly rounded corners (use 0pt for sharp corners)
}

\title[Sharp fundamental gap on spheres]{A sharp fundamental gap estimate on spheres\\ in terms of the principal eigenvalue}

\author{Zhiqin Lu}
\address{Department of Mathematics\\
       University of California, Irvine\\
         Irvine, CA 92697}
\email{\href{mailto:zlu@uci.edu}{zlu@uci.edu}}
\author{Shoo Seto}
\address{Department of Mathematics\\
         California State University, Fullerton\\
         Fullerton, CA 92831}
\email{\href{mailto:shoseto@fullerton.edu}{shoseto@fullerton.edu}}
\author{Malik Tuerkoen}
\address{Department of Mathematics\\
       University of California, Irvine\\
         Irvine, CA 92697}
\email{\href{mailto:mtuerkoe@uci.edu}{mtuerkoe@uci.edu}}

\begin{document}

\begin{abstract}
The fundamental gap of a domain is the difference between the first two Dirichlet eigenvalues of the Laplacian. For convex domains in the round sphere $\Sn$, it is known that the gap is at least $3\pi^2/D^2$, where $D$ is the diameter, but this estimate is not attained and is far from optimal for domains of large diameter. In this note we establish a lower bound which is attained: writing $\la_1=\nu_1(\nu_1+n-1)$, we show $\la_2-\la_1\ge n+2\nu_1$, with equality precisely for the convex domains of diameter $\pi$. As a consequence, the hemisphere is the unique convex domain of least fundamental gap in every dimension $n\geq 2$. 
\end{abstract}

\maketitle
\section{Introduction}

Given a bounded domain $\Om$ in a Riemannian manifold, we consider the Dirichlet eigenvalue problem
\[
-\Delta u=\la u\ \text{ in }\Om,\qquad u|_{\partial\Om}=0,
\]
whose eigenvalues satisfy $0<\la_1<\la_2\le\la_3\le\cdots\to\infty$.  Let $u_j$ be a real eigenfunction corresponding to $\lambda_j$, with
$u_1 > 0$ in $\Omega$. The \emph{fundamental gap} is the difference
\[
\Gamma(\Om)=\la_2(\Om)-\la_1(\Om)>0 .
\]
For convex domains in $\R^n$ of diameter $D$, Singer, Wong, Yau and Yau \cite{SWYY} showed $\Gamma\ge\pi^2/(4D^2)$, and after a long series of improvements, Andrews and Clutterbuck \cite{AC} proved the sharp estimate $\Gamma\ge3\pi^2/D^2$, resolving the fundamental gap conjecture. Their proof introduced a two-point maximum principle to establish a sharp modulus of concavity for $\log u_1$.

There has since been a great deal of work on the fundamental gap in other geometries. For convex domains in the round sphere, Lee and Wang \cite{LW} proved that the first eigenfunction is log-concave, and Seto, Wang and Wei \cite{SWW}, He and Wei \cite{HW}, and Dai, Seto and Wei \cite{DSW} generalized the two-point modulus of concavity estimate and established
\begin{equation}\label{eq:SWW}
\Gamma(\Om)\ \ge\ \frac{3\pi^2}{D^2}\qquad\text{for convex }\Om\subset\Sn,\ n\ge2 .
\end{equation}
On surfaces of positive curvature, log-concavity and gap estimates were obtained by Khan, Nguyen, Tuerkoen, and Wei \cite{KNTW} (see also \cite{KTW}).  Furthermore, on convex domains of $\mathbb{S}^n$, they recover F.-Y. Wang's \cite{W} quantitative Hessian estimate and give a gap estimate depending on the principal eigenvalue
\begin{align*}
\Gamma>
\frac{\pi^2}{D^2}
+\frac{\sqrt{n^2+4\lambda_1}-1}{2}.
\end{align*}

In contrast, in hyperbolic space the gap of a convex domain of fixed diameter can be arbitrarily small \cite{BCNSWW}.

The estimate \eqref{eq:SWW} is modeled on the Euclidean one, and on the sphere it is not attained. In fact, it is far from sharp for large domains: a convex domain in $\Sn$ has diameter at most $\pi$, and at $D=\pi$ the right-hand side of \eqref{eq:SWW} equals $3$, whereas the hemisphere has $\la_1=n$, $\la_2=2(n+1)$ and hence gap $n+2$. This raises the question of ``Which convex spherical domain minimizes the fundamental
gap?'' We show that the minimum is $n+2$, attained only by
hemispheres.

Throughout, a \emph{convex domain} is a nonempty open geodesically convex subset of an open hemisphere of $\Sn$, $n\ge2$. Its diameter $D$ satisfies $D\le\pi$, and $D=\pi$ is allowed (for instance, lunes and the hemisphere itself). For such a domain we define $\nu_j=\nu_j(\Om)>0$, $j=1,2$, by
\begin{equation}\label{eq:nu}
\nu_j(\nu_j+n-1)=\la_j .
\end{equation}
Equivalently, $|x|^{\nu_j}u_j(x/|x|)$ is a harmonic function on the cone over $\Om$ in $\R^{n+1}$. By domain monotonicity $\la_1\ge n$, so $\nu_1\ge1$, with equality only for the hemisphere.

\begin{theorem}\label{thm:gap}
Let $n\ge2$, and let $\Omega\subset\Sn$ be a convex domain contained in a hemisphere. Let $N=n+2\nu_1$ and $D=\diam\Omega$. Then
\begin{equation}\label{eq:gap}
             \lambda_2-\lambda_1\ge N
             =1+\sqrt{(n-1)^2+4\lambda_1}.
\end{equation}
Equality holds if and only if $D=\pi$.

More precisely, when $D<\pi$, let $\Lambda_N(D)$ be the first
nonzero Neumann eigenvalue of
\begin{equation}\label{eq:model}
\begin{cases}
 -\bigl((\cos t)^{N-1} y'\bigr)'=\Lambda (\cos t)^{N-1} y &\textup{ on }(-D/2,D/2),\\
 y'(-D/2)=y'(D/2)=0.
 \end{cases}
\end{equation}
Then $\lambda_2-\lambda_1\ge\Lambda_N(D)>N$.
\end{theorem}

\begin{remark}
For $0<D<\pi$, let $\bar\lambda_1(N,D)$ denote the first
Dirichlet eigenvalue of
\[
\begin{cases}
    -\bigl((\cos t)^{N-1} z'\bigr)'
    = \bar{\lambda} (\cos t)^{N-1} z,
    &\text{ on } (-D/2,D/2),\\
     z(-D/2)=z(D/2)=0.
    \end{cases}
\]
In the proof of
Proposition \ref{prop:one-point-dirichlet-gap} we see more precisely that
\[
    \Lambda_N(D)-N=\bar\lambda_1(N+2,D).
\]
Thus the improvement over $N$ in the model bound is exactly the
first eigenvalue of the Dirichlet problem of the same model with dimension $N+2$.
\end{remark}
\begin{remark}
Following the argument of Shi and Zhang \cite{SZ}, one obtains
the following explicit lower bound for the one-dimensional
model:
\[
\Lambda_N(D) \geq
\sup_{s\in(0,1)}
\left\{
4s(1-s)\frac{\pi^2}{D^2}+s(N-1)
\right\}.
\]
In particular, taking $s=1/2$, we obtain
\begin{align*}
\lambda_2-\lambda_1
&\geq \frac{\pi^2}{D^2}
+\frac{1}{2}\sqrt{(n-1)^2+4\lambda_1} 
\end{align*}
which improves the lower bound given in
\cite{KNTW}.
\end{remark}

\begin{corollary}\label{cor:hemisphere}
For every convex domain $\Om\subset\Sn$, $n\ge2$, we have $\la_2-\la_1\ge n+2$, with equality if and only if $\Om$ is a hemisphere. In particular, combining this bound with  \eqref{eq:SWW} gives
\[
\la_2-\la_1\ \ge\ \max\Big\{\frac{3\pi^2}{D^2},\ n+2\Big\}.
\]
\end{corollary}

\begin{remark}
The equality classes in Theorem \ref{thm:gap} and Corollary \ref{cor:hemisphere} reflect two
different features of the estimate. Every convex spherical suspension
attains the bound $n+2\nu_1$, whereas the universal minimum $n+2$ is
attained only by the hemisphere. In dimension two, these suspensions
are lunes. In higher dimensions their cross-sections have considerably
more geometric freedom, even when the first two eigenvalues are fixed.
Appendix \ref{app:equality-geometry} describes this freedom and shows that $C^1$ regularity at a
suspension pole forces the domain to be a hemisphere.
\end{remark}
\begin{remark}
   Let $\mathbb{S}^n_K$ be the round sphere of radius $K^{-1/2}$, where $K > 0$. For a convex domain $\Omega \subset \mathbb{S}^n_K$, rescaling gives
    \begin{align*}
\lambda_2-\lambda_1\geq \max\left\{\frac{3\pi^2}{D^2},(n+2)K\right\}.
    \end{align*}
    The two terms coincide at $D_*=\frac{\pi}{\sqrt{K}}\sqrt{\frac{3}{n+2}}$. For $D < D_*$, the
Euclidean term gives the stronger bound. For $D > D_*$, the
stronger bound is the gap of the hemisphere.

    At small diameter, the Euclidean fundamental gap inequality gives the sharp universal lower bound to leading order. A spherical domain can also collapse while retaining a fixed positive diameter. In this regime the diameter estimate stays bounded, whereas the principal eigenvalue records the shrinking inradius. Our estimate converts this growth into a lower bound for the fundamental gap and is attained throughout the family of spherical suspensions.
\end{remark}

Theorem~\ref{thm:gap} can be restated in terms of cones.

\begin{corollary}\label{cor:cones}
Let $C\subsetneq\R^{n+1}$ be an open convex cone and let $\nu_1<\nu_2$ be the two smallest degrees of homogeneous harmonic functions on $C$ which vanish on $\partial C$. Then $\nu_2-\nu_1\ge1$, with equality if and only if $C$ contains a line.
\end{corollary}

The main tool is the following concavity estimate which is stronger than previous concavity estimates namely it is a \emph{power-concavity} estimate.

\begin{theorem}
\label{thm:cone-modulus-of-concavity}
Let $\Omega \subset \mathbb{S}^n$, $n \ge 2$, be a geodesically convex
domain contained in an open hemisphere of the unit sphere. Let $u_1>0$
be a first Dirichlet eigenfunction on $\Omega$, with eigenvalue
$\lambda_1$, and let $\nu_1>0$ be determined by
\[
    \nu_1(\nu_1+n-1)=\lambda_1.
\]
Then \begin{equation}\label{ineq: strong power concavity estimate}
    \Hess_{\mathbb{S}^n} (u_1^{1/\nu_1})+(u_1^{1/\nu_1})g\leq 0.
\end{equation}

\end{theorem}

\begin{remark} Previously, it was only known that the first Dirichlet eigenfunction on convex domains in $\mathbb S^n$ is log-concave. The above estimate strengthens log-concavity. For $w=\log(u_1)$, the power concavity can be written as
\[
    \operatorname{Hess}_{\mathbb S^n}w +\frac{1}{\nu_1}dw\otimes dw \le -\nu_1 g .
\]
Further, we have not been able to show \eqref{ineq: strong power concavity estimate} via a constant rank theorem but via a two-point maximum principle, see Remark \ref{rem: two point} for a brief discussion on this. 
\end{remark}

\subsection{Idea of the proof}
The main ingredient in the proof is to relate the fundamental gap problem of a convex domain $\Omega \subset \mathbb S^n$ to the power concavity of the harmonic function in unbounded and convex cones in $\mathbb R^n.$ Let $C$ be the pointed and convex cone through $\Omega,$ we first show that the positive harmonic function in $C$ that vanishes on $\partial C$ is power concave. This gives a strong power concavity estimate of the first Dirichlet eigenfunction on convex domains in the sphere.
This implies \eqref{ineq: strong power concavity estimate}. Then using this strong concavity estimate, we can frame the gap problem in the framework of \emph{finite} dimensional Bakry-\'Emery curvature. 
Recall that $N$-dimensional $\Psi$-weighted Ricci curvature is given by\[\operatorname{Ric}^N_\Psi
 :=\operatorname{Ric}+\Hess\Psi-\frac{d\Psi\otimes d\Psi}{N-n},\]
where $n$ is the dimension of the sphere. 
This is the key new ingredient in the proof. Previously, due to the sole log-concavity of the eigenfunction, we were only able to use the infinite Bakry-\'Emery curvature estimate. A weighted Lichnerowicz estimate yields \eqref{eq:gap}.

\subsection{Overview of the paper}
In \S \ref{sec:prelim} we establish power concavity of the first Dirichlet
eigenfunction by passing to its homogeneous harmonic extension on the
Euclidean cone. \S \ref{sec:gapest} converts this concavity into a
finite-dimensional weighted Ricci curvature bound and proves the
fundamental gap estimate, including strictness when $D<\pi$.
\S \ref{sec:equality} identifies the domains of diameter $\pi$ as spherical
suspensions and computes their spectra, completing the equality
characterization and the proofs of the corollaries. Appendix \ref{app:equality-geometry} then
describes the geometry of the equality domains: what their first two
eigenvalues determine, what freedom remains in higher dimensions, and
why boundary regularity reduces the equality class to the hemisphere.

\subsection{Acknowledgments}The authors would like to thank Gabriel Khan, Guofang Wei, and Xianzhe Dai for helpful mathematical discussions.

\subsection{AI Disclosure}
The authors used publicly available generative AI models such as Claude Fable 5.2 and ChatGPT 6.2 in the process of writing this article. The authors independently verified the mathematical content and take full responsibility for it.

\section{Power concavity of the first eigenfunction}\label{sec:prelim}
In this section we establish \eqref{ineq: strong power concavity estimate}
for the first Dirichlet eigenfunction $u_1$ on a convex domain $\Omega\subset \mathbb{S}^n$. Thus
    \begin{align*}
        \Delta_{\mathbb{S}^n}u_1=-\lambda_1u_1 \quad \text{in }\Omega, \quad u_1 = 0 \quad \text{on }\partial \Omega.
    \end{align*}
    We begin by proving the
log-concavity of its positive homogeneous harmonic extension to the
Euclidean cone $C(\Omega)$. We denote this harmonic function by $h$. Combining this log-concavity with homogeneity,
we obtain the power-concave inequality \eqref{ineq: strong power concavity estimate}. Here and in the following we denote \[C(\Omega)=\left\{x\in \mathbb R^{n + 1}\backslash\{0\} \ | \ \tfrac{x}{|x|} \in \Omega\right\},\]
where $|\cdot |$ denotes standard Euclidean length. Writing $r = |x|$ and $\theta = \tfrac{x}{|x|},$ we can rewrite $C(\Omega)$ in polar coordinates \begin{align}
    \label{eq: cone in polar coordinates} C(\Omega)=\{r\theta \ | \ r>0, \theta \in \Omega\}.
\end{align}
This is convenient, as the positive harmonic function $h$ that vanishes on $\partial C(\Omega)$ is homogeneous and can be expressed in polar coordinates in terms of $u_1.$ Define $\nu_1>0$ by \[\nu_1(\nu_1+n-1)=\lambda_1,\] set  \begin{align}
    \label{eq: def of h} h(x)=r^{\nu_1}u_1(\theta), \quad \text{for }x = r\theta \in C(\Omega).
\end{align}
In particular, with a slight abuse of notation, we can write $h(x)  = h(r,\theta)$ for $x = r\theta \in C(\Omega)$ as separate variables in the definition of $h.$
% This estimate provides the finite-dimensional weighted Ricci curvature
% bound underlying the sharp fundamental gap estimate.
\begin{lemma}\label{log-concavity}
    In the notation above, the function $h$ defined by \eqref{eq: def of h} satisfies 
    \begin{align}
        \label{eq: h} \Delta_{\mathbb{R}^{n+1}} h = 0 \quad \text{in }C(\Omega), \quad h = 0 \quad \text{on }\partial C(\Omega).
    \end{align}
    Moreover, $h$ is log-concave, that is, 
    \begin{equation*}
        \Hess_{\mathbb{R}^{n+1}}\log h \leq 0 \quad \text{ in }C(\Omega).
    \end{equation*}
\end{lemma}

\begin{proof}
    The claims \eqref{eq: h} are straightforward to verify in polar coordinates.  For $R>0$, consider the bounded convex domain 
    \begin{align*}
        C_R=C(\Omega)\cap B_R(0).
    \end{align*}
    Put $\alpha=\nu_1+\frac{n-1}{2}>0$ and let $J_\alpha$ be the Bessel function of the first kind of order $\alpha$, i.e., 
    \begin{align*}
        r^2\frac{d^2J_\alpha}{dr^2}+r\frac{dJ_\alpha}{dr}+(r^2-\alpha^2)J_\alpha=0, \quad J_\alpha(0) = 0.
    \end{align*}
    For $x=r\theta \in C_R$, we define an eigenfunction on the bounded cone $C_R$. In fact, with slight abuse of notation, let $h_R(x) = h_R(r,\theta)$ for $x = r\theta \in C(\Omega)$ be defined by
    \begin{align*}
    h_R(r,\theta)=\Gamma(\alpha+1)\left(\frac{2}{\kappa_R}\right)^\alpha r^{-(n-1)/2}J_\alpha(\kappa_R r)u_1(\theta),    
    % :=f_R(r)u_1(\theta).
    \end{align*}
    where $\kappa_R=\frac{j_{\alpha,1}}{R}$ and $j_{\alpha,1}$ is the first positive zero of $J_\alpha.$
    The normalization is chosen so the leading radial term at the vertex is $r^{\nu_1}$ (see the expansion following \eqref{eq: bessel}).
    A direct calcuation in polar coordinates gives
    \begin{align*}
        -\Delta_{\mathbb{R}^{n+1}}h_R=\kappa_R^2h_R \text{ in }C_R, \quad h_R = 0 \text{ on } \partial C(\Omega).
    \end{align*}
    The lateral boundary condition follows from $u_1 = 0$ on $\partial\Omega$,
and the cap condition follows from $J_\alpha(j_{\alpha,1})=0$. At the vertex,
the radial factor is $O(r^{\nu_1})$ by \eqref{eq: bessel}. From domain monotonicity, we have $\lambda_1(\Omega)\geq n$ so that $\nu_1 \geq 1$, thus $h_R \in H^1_0(C_R)$.    Hence $h_R$ is the first Dirichlet eigenfunction on $C_R.$

      By the Brascamp-Lieb theorem \cite{BL} (see also \cite[Appendix~B]{SWYY}) we have
    \begin{align*}
        \Hess_{\mathbb{R}^{n+1}}\log h_R \leq 0 \quad \text{ in }C_R.
    \end{align*}
    From the expansion (see, e.g., \cite{DLMF})
    \begin{align}\label{eq: bessel}
        J_\alpha(\kappa_R r) = \sum_{m=0}^{\infty} \frac{(-1)^m}{m! \, \Gamma(m + \alpha + 1)} \left(\frac{\kappa_Rr}{2}\right)^{2m + \alpha},
    \end{align}
     we have
    \begin{align*}
        h_R(r,\theta)=r^{\nu_1}u_1(\theta)\left(1-\frac{\kappa_R^2r^2}{4(\alpha+1)}+O(\kappa_R^4r^4)\right).
    \end{align*}
    As $R\to \infty$, $\kappa_R\to 0$ and $h_R\to h$ pointwise.  Every segment in $C(\Omega)$ lies in $C_R$ for all sufficiently large $R$. Passing to the limit along the segment proves log-concavity of $h$.
\end{proof}

We are now ready to prove the power concavity inequality.

\begin{proof}[Proof of Theorem \ref{thm:cone-modulus-of-concavity}]
Write $\nu=\nu_1$, let $C=C(\Omega)$ be as in \eqref{eq: cone in polar coordinates}, and let
$h(r\theta)=r^\nu u_1(\theta)$ be the harmonic extension from
Lemma \ref{log-concavity}. We first use homogeneity to strengthen the log-concavity
of $h$ to $1/\nu$-power concavity; that is, we show that
\[
f=h^{1/\nu}
\]
is concave on $C$.

By Lemma \ref{log-concavity}, $\log h$ is concave, so the superlevel set
\[
\{X\in C:h(X)\ge1\}
 =\{X\in C:f(X)\ge1\}
\]
is convex. Moreover, $f$ is positive and homogeneous of degree one.  Let $t\in (0,1)$. 
For $X,Y\in C$ we have $(1-t)X,tY\in C$.  Write $X_t=(1-t)X$ and $Y_t=tY$, and let $a=f(X_t)$ and $b=f(Y_t)$.

By homogeneity,
\[
    f(\tfrac{X_t}{a})=f(\tfrac{Y_t}{b})=1,
\]
so that $\tfrac{X_t}{a}, \tfrac{Y_t}{b} \in \{f\geq 1\}.$
Convexity of $\{f\ge 1\}$ now gives
\[
    \frac{X_t+Y_t}{a+b}
    =\frac{a}{a+b}\frac{X_t}{a}
     +\frac{b}{a+b}\frac{Y_t}{b}
    \in\{f\ge 1\},
\]
so that $f(X_t+Y_t)\geq a+b=f(X_t)+f(Y_t)$ by homogeneity.  Using homogeneity once more, we obtain 
\begin{align*}
f((1-t)X+tY)=f(X_t+Y_t)\ge f(X_t)+f(Y_t)=(1-t)f(X)+tf(Y),
\end{align*}
which shows concavity.
We now prove \eqref{ineq: strong power concavity estimate}. Set
$U=u_1^{1/\nu}$, so that $f(r\theta)=rU(\theta)$.  Fix $\theta \in \Omega$ and a unit tangent vector $e\in T_\theta\mathbb S^n$. Along the great circle $\gamma(t)=(\cos(t))\theta+(\sin(t))e$, we have $f(\gamma(t))=U(\gamma(t))$.  Using $\gamma''(0)=-\theta$, we get
\begin{align*}
    (\Hess_{\mathbb  S^n} U)_\theta(e,e)=(f\circ \gamma)''(0)=(\Hess_{\mathbb{R}^{n+1}}f)_\theta(e,e)-Df_\theta \cdot \theta,
\end{align*}
where $Df_\theta$ denotes the Euclidean gradient of $f$ at $\theta$ considered as a point in $\mathbb R^{n+1}$  and $\cdot $ denotes the standard inner product on $\mathbb R^{n+1}.$
By concavity, $\Hess_{\mathbb{R}^{n+1}}f_\theta(e,e) \leq 0$ and by homogeneity
\begin{align*}
    \frac{d}{dt}f(t\theta)|_{t=1}=f(\theta)=Df_\theta \cdot \theta.
\end{align*}
Since $f(\theta)=U(\theta)$, we have
\begin{align*}
\Hess_{\mathbb S^n}U\leq -Ug,
\end{align*}
as desired.
\end{proof}

\begin{remark}
In the proof of Theorem \ref{thm:cone-modulus-of-concavity} we showed that the positive harmonic function in the convex and pointed cone that vanishes on the boundary is power concave. In a forthcoming paper, the first and third authors study related concavity questions in unbounded convex domains in \cite{LT}. 
\end{remark}

\begin{remark}\label{rem: two point}
    We would like to point out that there is also a two-point maximum principle proof of Theorem \ref{thm:cone-modulus-of-concavity}. In fact, following the work of \cite{SWW} combined with a continuity method, one can show that there is a family of functions \[\psi_{b,\delta}(s)=-b\tan s+\delta,\] that satisfy the necessary ODE inequalities to apply the elliptic version of Theorem 3.2 in \cite{SWW}. One has to carefully choose $b$ and $\delta$ to start a continuity method and let $\delta \to 0$ and $b \to \nu_1$ to obtain the result. We omit details here as the necessary notation and explanation involved to explain this in detail is rather extensive and does not simplify the exposition of this paper. 
\end{remark}
\color{black}
\section{The gap estimate}\label{sec:gapest}

To prove the gap estimate, we consider the weighted eigenvalue problem satisfied by the quotient $u_2/u_1$ of the second and first Dirichlet eigenfunctions.

\begin{proposition}\label{prop:one-point-dirichlet-gap}
Let $\Omega$ be a convex domain contained in an open hemisphere of the unit sphere $(\mathbb S^n,g)$, $n\ge 2$. Let
$\lambda_1<\lambda_2$ be its first two Dirichlet eigenvalues and let $u_1>0$ be a first eigenfunction. Define
$\nu_1>0$ by $\lambda_1=\nu_1(\nu_1+n-1)$. Assume that
\begin{equation}\label{eq:one-point-ground-state}
 U=u_1^{1/\nu_1}
 \qquad\text{satisfies}\qquad
 \Hess_{\mathbb{S}^n} U+Ug\le 0\quad\text{in }\Omega .
\end{equation}
Set $N=n+2\nu_1$ and $D=\operatorname{diam}\Omega$. Then
\[
 \lambda_2-\lambda_1\ge N=1+\sqrt{(n-1)^2+4\lambda_1}.
\]

More precisely, for $0<d<\pi$, let $\Lambda_N(d)$ be the first positive
Neumann eigenvalue of
\[
 -((\cos t)^{N-1}y')'=\Lambda (\cos t)^{N-1} y\quad\text{on }(-d/2,d/2),\qquad
 y'(-d/2)=y'(d/2)=0.
\]
If $D<\pi$, then $\lambda_2-\lambda_1\ge\Lambda_N(D)>N$. 
\end{proposition}

\begin{proof}
For convenience, normalize $\int_\Omega u_1^2\,dV_g=1$. Set $N=n+2\nu_1$, $\Psi=-2\log u_1=-2\nu_1\log U$, and
$d\mu=e^{-\Psi}dV_g=u_1^2\,dV_g$. With the convention $\Delta=\operatorname{div}\nabla$,
the weighted Laplacian is 
\begin{align*}
    Lz:=e^{\Psi}\diver(e^{-\Psi}\nabla z)=\Delta z-\langle\nabla\Psi,\nabla z\rangle=\Delta z+2\langle \nabla \log u_1,\nabla z\rangle.
\end{align*}
Let $u_2$ be a second Dirichlet eigenfunction and set $w=u_2/u_1$.  Then 
\begin{equation}
    -Lw=(\lambda_2-\lambda_1)w \text{ in }\Omega.
\end{equation}

Using the power-concavity \eqref{eq:one-point-ground-state}, we have
$N$-dimensional weighted Ricci tensor lower bound
\begin{equation}\label{eq:one-point-weighted-ricci}
 \operatorname{Ric}^N_\Psi
 :=\operatorname{Ric}+\Hess\Psi-\frac{d\Psi\otimes d\Psi}{N-n}
 =(n-1)g-2\nu_1\,\frac{\Hess U}{U}
 \ge (N-1)g.
\end{equation}
Note that $\Hess$ is the Hessian on $\mathbb{S}^n$. 
Choose positive values $\varepsilon_j$ for $j \in \mathbb N$ such that $\varepsilon_j \to 0^+$ as $j \to \infty$, and define superlevel sets $G_j=\{U>\varepsilon_j\}$. The continuous vanishing of
$u_1$ at $\partial\Omega$ and since $u_1 > 0$ in $\Omega,$ we get $G_j\subsetneq \Omega$.  Since $U$ is smooth in the interior of $\Omega$, $G_j$ has smooth boundary and is convex due to the concavity of $U.$
Suppose the first positive Neumann eigenvalue of $-L$ on each $G_j$
is bounded below by a common constant $\kappa>0$. For $z\in H^1(G_j)$, using $z-\frac{1}{\mu(G_j)}\int_{G_j} z\,d\mu$ in the variational
characterization of the first positive Neumann eigenvalue,
\[
 \kappa\left(\int_{G_j}z^2\,d\mu-
 \frac{\bigl(\int_{G_j}z\,d\mu\bigr)^2}{\mu(G_j)}\right)
 \le\int_{G_j}|\nabla z|^2\,d\mu .
\]

Letting $j\to\infty$ we obtain
\[
\kappa \left(\int_{\Omega}z^2\,d\mu-
 \bigl(\int_{\Omega}z\,d\mu\bigr)^2\right)
\le
\int_\Omega 
\left|\nabla z\right|^2\,d\mu.
\]

For $\eta\in C_c^\infty(\Omega)$ take $z=\eta/u_1$.  Testing the weak equation for $u_1$ with
$\eta^2/u_1\in C_c^\infty(\Omega)$ gives the identity
\begin{align*}
 \int_{\Omega} u_1^2\left|\nabla\left(\tfrac{\eta}{u_1}\right)\right|^2\,dV_g
 &=\int_{\Omega}\bigl(|\nabla\eta|^2-
   \langle\nabla u_1,\nabla(\tfrac{\eta^2}{u_1})\rangle\bigr)\,dV_g\\
 &=\int_{\Omega}\bigl(|\nabla\eta|^2-\lambda_1\eta^2\bigr)\,dV_g .
\end{align*}
Substitution into the preceding inequality gives
\begin{equation}\label{eq:one-point-transferred}
 \kappa\left(\int_\Omega\eta^2\,dV_g-
       \left(\int_\Omega\eta u_1\,dV_g\right)^2\right)
 \le \int_\Omega\bigl(|\nabla\eta|^2-\lambda_1\eta^2\bigr)\,dV_g .
\end{equation}
Both sides of \eqref{eq:one-point-transferred} are
continuous on $H_0^1(\Omega)$. Taking $\eta\to u_2$ by density and using
$\int_\Omega u_1u_2\,dV_g=0$ proves $\lambda_2-\lambda_1\ge \kappa$.

Next we show the lower bound holds for $\kappa=N$.  Fix $G=G_j$ and let $z$ be a first nonconstant Neumann eigenfunction
of $-L$ on $G$, with eigenvalue $\kappa_j>0$. The weighted Bochner identity
and \eqref{eq:one-point-weighted-ricci} give
\[
 \tfrac12 L|\nabla z|^2
 \ge \langle\nabla z,\nabla Lz\rangle
      +\frac{(Lz)^2}{N}+(N-1)|\nabla z|^2 .
\]
Indeed, writing $B=\langle\nabla\Psi,\nabla z\rangle$, the Hessian and
drift terms in the identity satisfy
\[|\Hess z|^2+\frac{B^2}{2\nu_1}\ge\frac{(\Delta z)^2}{n}+\frac{B^2}{2\nu_1}\ge\frac{(\Delta z-B)^2}{N}=\frac{(Lz)^2}{N}.\]
With $\mathbf n$ the outward unit normal, the Neumann condition and
convexity give
\begin{align}
    \tfrac12\partial_{\mathbf n}|\nabla z|^2
=-\mathrm{II}(\nabla z,\nabla z)\le0 \text{ on }\partial G,
\end{align} where
$\mathrm{II}(X,Y)=\langle\nabla_X\mathbf n,Y\rangle$.
Integrating, using $Lz=-\kappa_j z$ and
$\int_G|\nabla z|^2\,d\mu=\kappa_j\int_Gz^2\,d\mu$, we obtain
\[
 0\ge (N-1)\kappa_j\left(1-\frac{\kappa_j}{N}\right)
       \int_Gz^2\,d\mu .
\]
Hence $\kappa_j\ge N$. Applying \eqref{eq:one-point-transferred} with $\kappa=N$
proves the first assertion, including when $D=\pi$.

It remains to show the one-dimensional comparison for $D<\pi$. In this case, we get a strictly larger lower bound. We use the eigenvalue comparison of Bakry-Qian \cite[Theorem 14]{BQ}. Let a smooth compact weighted
$n$-manifold with convex boundary have smooth positive density
$e^{-\Psi}$ and intrinsic diameter at most $d<\pi$. If
$\Ric^N_\Psi\ge(N-1)g$ for some real $N>n$, its weighted Laplacian
satisfies $\mathrm{CD}(N-1,N)$. Taking $R=N-1$ and dimension parameter
$N$ in their theorem gives the model operator
$y''-(N-1)\tan(t)y'$ on $[-d/2,d/2]$ with Neumann boundary conditions.   

Fix $0<D<\pi$, put $I_D=(-D/2,D/2)$, and let $y$ be a first
nonconstant Neumann eigenfunction of the model on $I_D$. By Sturm
oscillation, $y$ has exactly one zero. Choose its sign so that $y$ is
negative to the left of this zero and positive to the right. Since
\[
    ((\cos t)^{N-1} y')'=-\Lambda_N(D)\,(\cos t)^{N-1} y,
    \qquad y'(\pm D/2)=0,
\]
the function $(\cos t)^{N-1} y'$ increases from zero and then decreases to zero.
In particular, $y'>0$ throughout $I_D$. We differentiate the equation
\[
    y''-(N-1)\tan(t)y'=-\Lambda_N(D)y
\]
and substitute $y'=(\cos t)z$ to obtain
\[
    z''-(N+1)\tan(t)z'
    =-\bigl(\Lambda_N(D)-N\bigr)z.
\]
Since $D<\pi$, the function $z$ is positive on $I_D$ and vanishes at
both endpoints. It is therefore the first Dirichlet eigenfunction of
the spherical model with dimension parameter $N+2$. Denoting its
eigenvalue by $\bar\lambda_1(N+2,D)$, we obtain
\[
    \Lambda_N(D)=N+\bar\lambda_1(N+2,D).
\]
The Dirichlet eigenvalue is positive and strictly decreases as the
interval increases. Hence $\Lambda_N(D)>N$ and $\Lambda_N(D)$ is
strictly decreasing in $D$.

Since $\operatorname{diam}(G_j)\le D$, the Bakry--Qian comparison on
each $G_j$ gives the common Poincar\'e constant $\kappa=\Lambda_N(D)$.
Applying \eqref{eq:one-point-transferred} with this value of $\kappa$ yields
\[
    \lambda_2-\lambda_1\ge \Lambda_N(D)>N.
\]

Since the weight $(\cos t)^{N+1}$ is independent of $D$, strict
Dirichlet domain monotonicity on the nested intervals $I_D$ shows
that $\Lambda_N(D)$ is strictly decreasing in $D$ for fixed $N$.
\end{proof}

In terms of the homogeneity degrees, $\lambda_1+N=(\nu_1+1)(\nu_1+n)$, the bound $\lambda_2-\lambda_1\geq N$ is equivalent to $\nu_2\ge\nu_1+1$.

Theorem \ref{thm:cone-modulus-of-concavity} verifies the power-concavity hypothesis of
Proposition \ref{prop:one-point-dirichlet-gap}, which therefore gives all the lower bounds
in Theorem \ref{thm:gap}. In particular, $\lambda_2-\lambda_1>N$ when
$D<\pi$, so equality $\lambda_2-\lambda_1=N$ can occur only
when $D=\pi$. It remains to prove that every convex domain
of diameter $\pi$ attains equality. We establish this in
the next section, completing the proof of Theorem \ref{thm:gap}, and then
prove the corollaries.

\section{Domains of diameter \texorpdfstring{$\pi$}{pi}}\label{sec:equality}
For a unit vector $p$ and a convex domain $K$ in the unit sphere $\mathbb S^{n-1}$ of the hyperplane $p^\perp$, define the \emph{suspension}
\[
\Sigma_pK=\{\cos\theta\,p+\sin\theta\,\xi:\ 0<\theta<\pi,\ \xi\in K\}\subset\Sn .
\]
For $n=2$, $K$ is an open arc of length $\alpha\le\pi$ in a great circle, and $\Sigma_pK$ is the lune of angle $\alpha$.

\begin{lemma}\label{lem:susp}
A convex domain $\Om\subset\Sn$ has diameter $\pi$ if and only if $\Om=\Sigma_pK$ for some $p$ and some convex domain $K\subset\mathbb S^{n-1}$.
\end{lemma}

\begin{proof}
Suppose $\diam\Om=\pi$. By compactness, there are $p,q\in\overline\Om$ with $d(p,q)=\pi$, so $q=-p$.  Let $z\in\Om$, $z\neq \pm p$, and let $B\subset\Om$ be an open ball around $z$ not containing $\pm p$. Fix $z'\in B$ and take $p_k\in\Om$ with $p_k\to p$. The minimizing geodesics from $z'$ to $p_k$ lie in $\Om$ and converge to the minimizing geodesic from $z'$ to $p$ (unique since $d(z',p)<\pi$), which therefore lies in $\overline\Om$. The same holds for $-p$. So the open half great circle from $p$ to $-p$ through $z'$ lies in $\overline\Om$. The union of these half circles over $z'\in B$ is an open set contained in $\overline\Om$, hence in the interior of $\overline\Om$, which equals $\Om$ since $\Om$ is open and convex. In particular, the meridian through $z$ lies in $\Om$. Thus $\Om$ is a union of meridians, i.e., $\Om=\Sigma_pK$ with $K=\Om\cap p^\perp$. The set $K$ is open in $\mathbb S^{n-1}$, and it is convex because the great sphere $p^\perp\cap\Sn$ is totally geodesic. The converse is clear, since $\pm p\in\overline{\Sigma_pK}$.
\end{proof}

\begin{lemma}\label{lem:spec}
Let $K\subset\mathbb S^{n-1}$, $n\geq 2$, be a convex domain with Dirichlet eigenvalues $\la_j(K)$, and let $\beta_j>0$ be the solution of $\beta_j(\beta_j+n-2)=\la_j(K)$. Then the Dirichlet spectrum of $\Sigma_pK\subset\Sn$, counted with multiplicity, is
\[
\big\{(\beta_j+m)(\beta_j+m+n-1):\ j\ge1,\ m\ge0\big\}.
\]
\end{lemma}

\begin{proof}
In the coordinates $(\theta,\xi)\in(0,\pi)\times K$, the metric of $\Sn$ is $d\theta^2+\sin^2\theta\,g_{\mathbb S^{n-1}}$, and
\[
\Delta_{\Sn}=\partial_\theta^2+(n-1)\cot\theta\,\partial_\theta+\frac{1}{\sin^2\theta}\Delta_{\mathbb S^{n-1}} .
\]
Let $\{\phi_j\}_{j\geq 1}$ be an orthonormal basis of $L^2(K)$ consisting of Dirichlet eigenfunctions of $K$. For $u=f(\theta)\phi_j(\xi)$ the eigenvalue equation $-\Delta u=\la u$ becomes
\begin{equation}\label{eq:radial}
f''+(n-1)\cot\theta\,f'+\Big(\la-\frac{\beta_j(\beta_j+n-2)}{\sin^2\theta}\Big)f=0 .
\end{equation}

Setting $\beta=\beta_j$ and substituting
\[
    f(\theta)=(\sin\theta)^\beta h(\cos\theta)
\]
into \eqref{eq:radial}, with $x=\cos\theta$, we obtain
\[
    (1-x^2)h''-(2\beta+n)xh'
    +\bigl[\lambda-\beta(\beta+n-1)\bigr]h=0.
\]

Recall that the Gegenbauer polynomials  $C_m^{(\alpha)}(x)$,
$m=0,1,2,\ldots$, are a family of orthogonal polynomials
satisfying the differential equation (see \cite[Section 4.7]{Sz})
\[
    (1-x^2)h''-(2\alpha+1)xh'
    +m(m+2\alpha)h=0.
\]
For $\alpha>0$, they form a complete orthogonal system in
\begin{equation}\label{eq:completeortho}
    L^2\bigl((-1,1),(1-x^2)^{\alpha-\frac12}\,dx\bigr).
\end{equation}

The Dirichlet energy of $u$ is given by
\[
\begin{aligned}
\int_{\Sigma_p K}|\nabla u|^2\,dV_g
={}&\int_0^\pi (f')^2\sin^{n-1}\theta\,d\theta
\int_K\phi_j^2\,dV_K\\
&+\int_0^\pi f^2\sin^{n-3}\theta\,d\theta
\int_K|\nabla\phi_j|^2\,dV_K.
\end{aligned}
\]

Near $\theta=0$, we have $f(\theta)=O(\theta^\beta)$
and $f'(\theta)=O(\theta^{\beta-1})$, and analogous
estimates hold near $\theta=\pi$. Since
$2\beta+n-3>-1$, the corresponding Dirichlet energy
is finite near both poles. A standard cutoff argument
near the poles, together with $\phi_j\in H_0^1(K)$,
shows that $u\in H_0^1(\Sigma_p K)$.

Taking
\[
    \alpha=\beta+\frac{n-1}{2}
\]
and comparing the two differential equations, we obtain
\[
    \lambda-\beta(\beta+n-1)
    =m(m+2\beta+n-1),
\]
or equivalently,
\[
    \lambda=(\beta+m)(\beta+m+n-1).
\]

Thus, for each $j\geq 1$ and $m\geq 0$, we obtain an
eigenfunction
\[
    u_{j,m}(\theta,\xi)
    =(\sin\theta)^{\beta_j}
    C_m^{\left(\beta_j+\frac{n-1}{2}\right)}
    (\cos\theta)\phi_j(\xi)
\]
with corresponding eigenvalue
\[
    \lambda_{j,m}
    =(\beta_j+m)(\beta_j+m+n-1).
\]

Finally, for each fixed \(j\), using the change of variables \(x=\cos\theta\) in \eqref{eq:completeortho} and the completeness of the Gegenbauer polynomials (\cite{Sz}, Theorem 3.1.5 and \S 4.7) imply that the family
\[
\left\{(\sin\theta)^{\beta_j}
C_m^{(\beta_j+\frac{n-1}{2})}(\cos\theta)\right\}_{m\geq0}
\]
form a complete orthogonal system in
\(L^2((0,\pi),(\sin\theta)^{n-1}\,d\theta)\).
Together with the completeness of \(\{\phi_j\}_{j\geq1}\) in \(L^2(K)\), this shows that \(\{u_{j,m}\}_{j\geq1,m\geq0}\) forms a complete orthogonal system in \(L^2(\Sigma_pK)\), proving the assertion.
\end{proof}

\begin{proof}[Proof of Theorem~\ref{thm:gap}, equality for $D=\pi$]

Assume that $D=\pi$. By Lemma~\ref{lem:susp}, $\Om=\Sigma_p K$.
By Lemma~\ref{lem:spec}, the $(j,m)=(1,0)$ mode gives
\[
  \la_1(\Om)=\beta_1(\beta_1+n-1),
  \qquad\text{so}\qquad \nu_1(\Om)=\beta_1.
\]

The $(j,m)=(1,1)$ mode gives the eigenvalue
$(\beta_1+1)(\beta_1+n)$. Since this eigenvalue is strictly
larger than $\la_1(\Om)$, it is at least $\la_2(\Om)$. Hence
\[
  \la_2(\Om)-\la_1(\Om)
  \le (\beta_1+1)(\beta_1+n)-\beta_1(\beta_1+n-1)
  = n+2\beta_1 = N.
\]
Proposition \ref{prop:one-point-dirichlet-gap} gives the reverse inequality, so equality holds
when $D=\pi$. Since Proposition \ref{prop:one-point-dirichlet-gap} also gives strict inequality
when $D<\pi$, this proves the equality characterization.
\end{proof}

\begin{proof}[Proof of Corollary~\ref{cor:hemisphere}]
By Theorem~\ref{thm:gap}, $\la_2-\la_1\ge n+2\nu_1\ge n+2$. If equality holds then $\nu_1=1$, i.e., $\la_1(\Om)=n=\la_1(H)$, where $H\supset\Om$ is an open hemisphere. If $\Om\neq H$, there is a point of $\partial\Om$ in $H$, and a supporting hemisphere there shows that $H\setminus\overline\Om$ contains a nonempty open set; by strict domain monotonicity $\la_1(\Om)>\la_1(H)$, a contradiction. Conversely, for the hemisphere $\{x_{n+1}>0\}$ we have $u_1=x_{n+1}$, and $u_2=x_1x_{n+1}$, with $\la_1=n$ and $\la_2=2(n+1)$. The bound $3\pi^2/D^2$ is \eqref{eq:SWW}.
\end{proof}

\begin{proof}[Proof of Corollary~\ref{cor:cones}]
An open convex cone $C\neq\R^{n+1}$ has a supporting hyperplane at the origin.  Since $C$ is open, it lies in one of the corresponding open half-spaces. So $\Om=C\cap\Sn$ is a convex domain. A function $|x|^\nu u(x/|x|)$ is harmonic in $C$ and vanishes on $\partial C$ exactly when $u$ is a Dirichlet eigenfunction of $\Om$ with eigenvalue $\nu(\nu+n-1)$. Finally, $C$ contains a line if and only if $\overline\Om$ contains a pair of antipodal points, i.e.\ $\diam\Om=\pi$. The claim follows from Theorem~\ref{thm:gap}.
\end{proof}

The proof of Theorem \ref{thm:gap} identifies the entire equality class as the
family of convex spherical suspensions. This leaves a geometric
question: how much of a suspension is determined by its first two
eigenvalues? Appendix \ref{app:equality-geometry} explains the freedom in the cross-section and
shows that every nonhemispherical equality domain has a boundary
singularity at each suspension pole.

\appendix

\section{Rigidity of the equality domains}
\label{app:equality-geometry}

By Theorem \ref{thm:gap} and Lemma \ref{lem:susp}, the first two Dirichlet eigenvalues determine
whether a convex domain $\Omega\subset \mathbb S^n$, $n\ge2$, is a suspension. Indeed,
$\nu_2-\nu_1=1$ if and only if $D=\pi$. For a nonhemispherical equality
domain, the multiplicity of $\lambda_2$ also determines how many times
the suspension construction can be iterated.

Write $\Sigma^k K$ for the $k$-fold suspension of $K$ and $m_2$ for
the multiplicity of $\lambda_2$.

\begin{proposition}\label{prop:app-suspensions}
Suppose $D=\pi$ and $\nu_1(\Omega)=\nu>1$. Then, up to isometry,
\[
 \Omega=\Sigma^k K,\qquad K\subset \mathbb S^{n-k},\qquad
 \operatorname{diam}K<\pi,\qquad k=m_2(\Omega).
\]
Here $K$ is convex and $1\le k\le n-1$. Every such $k$ occurs for each
fixed $\nu>1$.
\end{proposition}

\begin{proof}
Let $K\subset \mathbb S^d$ be a convex domain, and write
$\lambda_j(K)=\beta_j(\beta_j+d-1)$ with $\beta_j>0$.
For $d\ge2$, Theorem \ref{thm:gap} gives $\beta_2\ge\beta_1+1$, with equality precisely when
$\operatorname{diam}K=\pi$. For $d=1$, the same assertion follows from
$\beta_j=j\pi/\alpha$ for an arc of length $\alpha\le\pi$.

By Lemma \ref{lem:spec}, the degrees on $\Sigma K$ are $\beta_j+\ell$,
$j\ge1$, $\ell\ge0$, counted with multiplicity. The first degree is
$\beta_1$. The mode $(j,\ell)=(1,1)$ gives the eigenfunction
$u_1\cos\theta$ and contributes once to the second degree $\beta_1+1$.
The only other contributions come from $\ell=0$
and $\beta_j=\beta_1+1$. Thus
\[
 m_2(\Sigma K)=
 \begin{cases}
  1,& \text{ if }\operatorname{diam}K<\pi,\\
  1+m_2(K)&\text{ if }\operatorname{diam}K=\pi.
 \end{cases}
\]
Starting from $\Omega$, pass to the cross-section in Lemma \ref{lem:susp}
as long as the diameter is $\pi$. Each step lowers the dimension by one
and preserves the first degree $\nu$. If we reach dimension one, the
arc has length $\pi/\nu<\pi$. Thus we reach a base of diameter less
than $\pi$ in some $k\le n-1$ steps. The formula above gives $m_2(\Omega)=k$.

Conversely, fix $1\le k\le n-1$ and put $d=n-k$. Choose a geodesic
ball $B_R\subset \mathbb S^d$ with $\lambda_1(B_R)=\nu(\nu+d-1)$.
Such a choice is possible since $\lambda_1(B_R)$ decreases continuously
from $+\infty$ to $d$ as $R$ increases from $0$ to $\pi/2$, by
domain monotonicity and radial rescaling of the Rayleigh quotient.
Since $2R<\pi$, the domain $\Sigma^k B_R$ has first degree $\nu$
and second eigenvalue of multiplicity $k$.
\end{proof}

All these domains have the same pair
$(\lambda_1,\lambda_2)=(\nu(\nu+n-1),(\nu+1)(\nu+n))$.
For $n=2$, the only possibility is a lune of angle $\pi/\nu$.
For $n\ge3$, the different multiplicities distinguish at least $n-1$
congruence classes. The two extremes are the suspension of a round cap
($k=1$) and a spherical wedge ($k=n-1$). The latter arises by suspending
an arc of length $\pi/\nu$ repeatedly, preserving the angular restriction
in the original two-plane.

\noindent\textbf{Boundary regularity.}
Suppose $\Omega=\Sigma_p K$ has $C^1$ boundary near $p$.
Let $\rho$ be a local defining function, positive in $\Omega$, with
$a=\nabla\rho(p)\ne0$. For each unit $\xi\in T_p \mathbb S^n$,
$\rho(\exp_p(t\xi))=t\langle a,\xi\rangle+o(t)$ as $t\downarrow0$.
Since $\exp_p(t\xi)\in\Omega$ exactly when $\xi\in K$ for $0<t<\pi$,
\[
 \{\xi\in \mathbb S^{n-1}:\langle a,\xi\rangle>0\}
 \subseteq K\subseteq
 \{\xi\in \mathbb S^{n-1}:\langle a,\xi\rangle\ge0\}.
\]
Openness forces $K$ to be the open hemisphere. Thus $C^1$ regularity
at either pole singles out the hemisphere among the equality domains
of Theorem \ref{thm:gap}. For the universal bound in Corollary \ref{cor:hemisphere}, equality
already forces $\nu_1=1$ without any boundary regularity assumption.

\end{document}